\documentclass[11pt]{amsart}
\usepackage[a4paper,hmargin=1in,vmargin=0.95in]{geometry}
\usepackage[T1]{fontenc}
\usepackage{amsmath,amssymb,amsthm}
\usepackage[hidelinks]{hyperref}
\usepackage{tikz-cd}
\newcommand{\CP}{\mathbb{CP}}
\newcommand{\Z}{\mathbb Z}

\newcommand{\Diff}{\operatorname{Diff}}
\newcommand{\im}{\operatorname{im}}

\newcommand{\coker}{\operatorname{coker}}
\newcommand{\MO}{MO\langle8\rangle}

\hypersetup{pdftitle={The smooth classification of complete intersections in low dimensions}}
\newtheorem{theorem}{Theorem}[section]
\newtheorem{lemma}[theorem]{Lemma}
\newtheorem{proposition}[theorem]{Proposition}
\newtheorem{corollary}[theorem]{Corollary}
\newtheorem{remark}[theorem]{Remark}
\makeatletter
\@namedef{subjclassname@2020}{\textup{2020} Mathematics Subject Classification}
\makeatother

\numberwithin{equation}{section}

\begin{document}
\title{The smooth classification of complete intersections in low dimensions}
\author[Wen Shen]{Wen Shen}
\address{College of Mathematics and Physics, Wenzhou University, Wenzhou, P.R.China}
\email{shenwen121212@163.com}


\maketitle

\begin{abstract}
We prove the Sullivan conjecture for smooth complete intersections
in complex dimensions $5$ and $6$, and in complex dimensions $7$,
$8$ and $9$ when the total degree is odd. In these cases, the total
degree, Pontryagin classes and Euler characteristic determine the
oriented diffeomorphism type. In complex dimension $7$ with even
total degree, we prove the conjecture for spin complete intersections.
In the nonspin case, the same data determine the oriented diffeomorphism
type up to connected sum with a homotopy $14$-sphere.

For even total degree, we combine complex conjugation in Kreck's modified
surgery framework with the bordism calculations of Fang and Wang
and Traving's Adams filtration bound. In the spin case of dimension
$7$, we use Crowley and Nagy's circle bundle argument together with
$\mathrm{tmf}$ to eliminate the homotopy sphere ambiguity.
For odd total degree, we use localization and complex conjugation
to compare the Hambleton--Madsen normal invariants.
\end{abstract}

\section{Introduction}

A complete intersection $X_n(\underline d)\subset\CP^{n+r}$ is the
transverse intersection of $r$ complex hypersurfaces of degrees
$\underline d=(d_1,\ldots,d_r)$. We regard $X_n(\underline d)$ as a
smooth manifold of real dimension $2n$ with its complex orientation.
Thom observed that the multidegree determines the oriented
diffeomorphism type. For $n\ge3$, Sullivan's conjecture asks
whether this type is determined by the integers
\[
  \mathrm{SD}_n(\underline d)
  =\bigl(d,(p_i(n,\underline d))_{i=1}^{\lfloor n/2\rfloor},
          \chi(X_n(\underline d))\bigr).
\]
Here $d=d_1\cdots d_r$ is the total degree and $\chi(X_n(\underline d))$
is the Euler characteristic. If $h_X$ is the restriction of the hyperplane
class of $\CP^{n+r}$, we write the Pontryagin classes of
$X_n(\underline d)$ as $p_i(X_n(\underline d))=p_i(n,\underline d)h_X^{2i}$.

In complex dimension $1$, the Euler characteristic determines the
oriented diffeomorphism type by the classification of closed oriented
surfaces.

In complex dimension $2$, a smooth complete intersection is a simply
connected $4$-manifold. Freedman's theorem \cite{Fr} determines its oriented
homeomorphism type from its intersection form, whose rank and signature
are determined by the Euler characteristic and the first Pontryagin
number. The smooth classification is more delicate. The total
degree can vary even among diffeomorphic complete intersections.
For example, $X_2(4)$, $X_2(3,2)$ and $X_2(2,2,2)$ are all K3
surfaces, with total degrees $4$, $6$ and $8$, respectively.

For $n\geq 3$, the converse to the Sullivan conjecture holds, since
diffeomorphic complete intersections have the same Sullivan data
\cite[Proposition~2.10]{CN}. In complex dimension $3$, the conjecture
itself follows from the classification theorems of Wall and Jupp for
simply connected $6$-manifolds \cite{Wall,J}. In complex
dimension $4$, Fang and Klaus proved that complete intersections with
the same Sullivan data are orientation-preserving diffeomorphic up to connected sum with a
homotopy $8$-sphere \cite{FK}. Crowley and Nagy subsequently
removed this ambiguity and proved the smooth classification
\cite{CN}. In complex dimensions $5$, $6$ and $7$, Fang
and Wang proved that complete intersections with the same Sullivan data
are related by an orientation-preserving homeomorphism \cite{FW}.

We prove the Sullivan conjecture in complex dimensions $5$ and $6$
and, for odd total degree, in complex dimensions $7$, $8$ and $9$.
In complex dimension $7$, we also prove the conjecture for spin
complete intersections of even total degree. For nonspin complete
intersections of even total degree in the same dimension, the only
remaining ambiguity is connected sum with the unique exotic
$14$-sphere \cite{KM}.

\begin{theorem}\label{thm:classification}
Let $X_n(\underline d)$ and $X_n(\underline d')$ be smooth complete
intersections with the same Sullivan data, and let $d$ be their
common total degree. Suppose that one of the following holds:
\begin{enumerate}
  \item $n\in\{5,6\}$;
  \item $n\in\{7,8,9\}$ and $d$ is odd;
  \item $n=7$, $d$ is even, and both complete intersections are spin.
\end{enumerate}
Then $X_n(\underline d)$ is orientation-preserving diffeomorphic to
$X_n(\underline d').$
\end{theorem}

\begin{theorem}\label{thm:classification-nonspin-sevenfold}
Let $X_7(\underline d)$ and $X_7(\underline d')$ be smooth nonspin
complete intersections with the same Sullivan data and even total
degree. Then there is a homotopy $14$-sphere $\Sigma$ such that $X_7(\underline d)$ is
orientation-preserving diffeomorphic to
$X_7(\underline d')\#\Sigma.$
\end{theorem}

The proof uses complex conjugation in two ways. In odd complex
dimension, it gives rise to an orientation-reversing
self-diffeomorphism of a complete intersection. It also induces
actions on twisted bordism groups and on normal invariants.
Section~\ref{sec:conjugation} establishes these properties.

For even total degree, Section~\ref{sec:even} combines Kreck's
modified surgery theory \cite{Kreck} with Fang and Wang's bordism
calculations \cite{FW} and Traving's Adams filtration bound.
In dimension $5$, orientation reversal and, in the spin cases,
Baraglia's formula for the $\alpha$-invariant \cite{Baraglia}
resolve the homotopy sphere ambiguity.
In dimensions $6$ and $7$, we use complex conjugation to compare
the normal smoothings in twisted bordism. This gives the
classification in dimension $6$ and leaves a possible homotopy
$14$-sphere summand in dimension $7$. In the spin case of dimension $7$, we eliminate this summand
by applying Crowley and Nagy's circle bundle argument \cite{CN}
and the $\mathrm{tmf}$-Hurewicz homomorphism
\cite{BMQ}.

For odd total degree, Section~\ref{sec:odd} compares the
Hambleton--Madsen normal invariants \cite{HM,CN} in dimensions
$5$ through $9$. At the prime $2$, we use Adams operations in real
$K$-theory in dimensions $5$ and $9$, and the calculation of
Crowley and Nagy in dimensions $6$, $7$ and $8$.
After inverting $2$, we use complex conjugation and the skeletal
filtration of complex projective space. Together, the two
comparisons give equality of the integral normal invariants.

\medskip
\paragraph{Notation.}
We write $\Z_{(2)}$ for the localization of $\Z$ at the prime $2$
and $\Z[1/2]$ for the ring obtained by inverting $2$.
For an abelian group $A$, we set
\[
   A_{(2)}=A\otimes_{\Z}\Z_{(2)},
   \qquad
   A[1/2]=A\otimes_{\Z}\Z[1/2].
\]
We denote the images of $a\in A$ in these groups by $a_{(2)}$
and $a_{[1/2]}$, respectively. For a space $Z$, we use $Z_{(2)}$
and $Z[1/2]$ for the corresponding localizations. If
$\theta\in[P,Z]$, then $\theta_{(2)}$ and $\theta_{[1/2]}$
denote the classes obtained by composing $\theta$ with the
respective localization maps.

\section{Complex conjugation}\label{sec:conjugation}

\subsection{Orientation reversal and homotopy spheres}

\begin{proposition}\label{prop:orientation}
Every smooth complex projective complete intersection of odd complex
dimension admits an orientation-reversing self-diffeomorphism.
\end{proposition}

\begin{proof}
Let $X=X_{2n+1}(\underline d)$ be defined by homogeneous polynomials
$F_1,\ldots,F_r$. Let $\overline X$ be the complete intersection
defined by the polynomials $\overline F_i$ obtained by conjugating
the coefficients of $F_i$. Since
$\overline F_i(\bar z)=\overline{F_i(z)}$, complex conjugation
restricts to an antiholomorphic diffeomorphism $k:X\to\overline X$.
With respect to the complex orientations, its sign is
$(-1)^{2n+1}=-1$.

The complete intersections $\overline X$ and $X$ have the same
multidegree. By Thom's argument, there is an
orientation-preserving diffeomorphism $t:\overline X\to X$.
The composite $t\circ k$ is the required self-diffeomorphism.
\end{proof}

We write $M\cong_{\Diff}^+N$ when there is an orientation-preserving
diffeomorphism from $M$ to $N$. For a closed connected oriented smooth
$m$-manifold $M$ with $m\ge7$, its oriented inertia group is
\[
  I(M)=\{[\Sigma]\in\Theta_m : M\#\Sigma\cong_{\Diff}^+ M\}.
\]

\begin{lemma}\label{lem:odd-spheres}
Suppose that $M$ and $N$ admit orientation-reversing
self-diffeomorphisms and that $N\cong_{\Diff}^+M\#\Sigma$.
Then $2[\Sigma]\in I(M)$, and the odd-order component of $[\Sigma]$
also lies in $I(M)$.
\end{lemma}

\begin{proof}
Write $-M$ for $M$ with the opposite orientation. The hypotheses give
orientation-preserving diffeomorphisms
\[
  M\#\Sigma\cong N\cong -N\cong(-M)\#(-\Sigma)\cong M\#(-\Sigma).
\]
Taking the connected sum of both ends with $\Sigma$ gives
$M\#(\Sigma\#\Sigma)\cong_{\Diff}^+M$, so $2[\Sigma]\in I(M)$.
The image of $[\Sigma]$ in $\Theta_m/I(M)$ therefore has order
dividing two. Its odd-order component is zero, which proves the
second assertion.
\end{proof}

\begin{corollary}\label{cor:theta10}
If $X_5(\underline d')\cong_{\Diff}^+X_5(\underline d)\#\Sigma$ for
some homotopy sphere $\Sigma$ with $[\Sigma]\in\Theta_{10}$, then
\begin{equation}\label{eq:odd-almost}
  X_5(\underline d')\cong_{\Diff}^+X_5(\underline d)\#\Sigma_2,
  \qquad [\Sigma_2]\in(\Theta_{10})_{(2)}\cong\Z/2,
\end{equation}
where $[\Sigma_2]$ is the $2$-primary component of $[\Sigma]$.
\end{corollary}

\begin{proof}
$X_5(\underline d)$ and $X_5(\underline d')$ admit orientation-reversing self-diffeomorphisms by
Proposition~\ref{prop:orientation}. Since
$\Theta_{10}\cong\Z/2\oplus\Z/3$, Lemma~\ref{lem:odd-spheres}
shows that the $3$-primary component of $[\Sigma]$ lies in
$I(X_5(\underline d))$. Removing it gives \eqref{eq:odd-almost}.
\end{proof}

\begin{lemma}\label{lem:spin-sphere}
Let $X=X_5(\underline d)$ and $X'=X_5(\underline d')$ be spin
complete intersections with the same total degree and Pontryagin
classes. If $X'\cong_{\Diff}^+X\#\Sigma_2$ and $2[\Sigma_2]=0$
in $\Theta_{10}$, then $[\Sigma_2]=0$.
\end{lemma}

\begin{proof}
Both $X$ and $X'$ are simply connected and hence have unique spin
structures. The given diffeomorphism therefore identifies the spin
structure on $X'$ with the connected-sum spin structure on $X\#\Sigma_2$.
The real Dirac index $\alpha$ takes values in
$KO_{10}(\mathrm{pt})\cong\Z/2$ and is invariant under spin bordism.
It follows that
\[
  \alpha(X')=\alpha(X)+\alpha(\Sigma_2).
\]
By \cite[Theorem~1.1]{Baraglia}, spin complete intersections of complex
dimension five with the same total degree and Pontryagin classes have
the same $\alpha$-invariant. Thus $\alpha(X')=\alpha(X)$ and
$\alpha(\Sigma_2)=0$. Since $\alpha$ is nonzero on the unique
element of order $2$ in $\Theta_{10}$, it follows that $[\Sigma_2]=0$.
\end{proof}

\subsection{Complex conjugation on twisted bordism}\label{sec:conj-bordism}

Let $X=X_n(\underline d)$, and let $j:X\to\CP^\infty$ be the composite
of the embedding in $\CP^{n+r}$ with the standard inclusion.
Let $\gamma$ be the conjugate of the tautological line bundle over
$\CP^\infty$, and write $h=c_1(\gamma)$ for the hyperplane class. Powers of line bundles
denote tensor powers. The stable normal twist of $X$ is the underlying real
bundle of the following rank-zero virtual complex bundle.
\[
  \xi=\sum_{i=1}^r(\gamma^{d_i}-\mathbf 1)-(n+r+1)(\gamma-\mathbf 1).
\]
We use the same symbol for this stable real bundle and its restrictions
to finite projective spaces. Its pullback $j^*\xi$ represents the stable
normal bundle of $X$. By \cite[Proposition~3]{Kreck}, the normal
$(n-1)$-type of $X$ is represented by
\[
  BO\langle n+1\rangle\times\CP^\infty
    \xrightarrow{\,p\oplus\xi\,}BO,
\]
where $p:BO\langle n+1\rangle\to BO$ is the $n$-connected cover.
The associated normal $(n-1)$-smoothing of $X$ is
$(\ast,j):X\to BO\langle n+1\rangle\times\CP^\infty$.

Let \(c:\CP^\infty\to\CP^\infty\) denote complex conjugation,
and let
\[
    e_2=[\CP^1]\in H_2(\CP^\infty;\Z)
\]
be the generator represented by the standard projective line with
its complex orientation. The map \(c\) preserves this projective
line and restricts to complex conjugation on \(\CP^1\), which
reverses its orientation. Hence
\begin{equation}\label{eq:conj-homology}
    c_*e_2=-e_2.
\end{equation}

For $\ell\in\CP^\infty$, the fibre of $\gamma$ over $\ell$ is
$\bar\ell$. Conjugation sends $v\in\gamma_\ell=\bar\ell$ to
$\bar v\in\gamma_{\bar\ell}=\ell$. This defines a real bundle involution
\[
   \widetilde c_\gamma:\gamma\longrightarrow\gamma,\qquad
   (\ell,v)\longmapsto(\bar\ell,\bar v)
\]
covering $c$. Conjugating each tensor factor gives the lift on
$\gamma^m$. On the trivial complex line $\mathbf 1$, use the lift
$(\ell,z)\mapsto(\bar\ell,\bar z)$. Both lifts reverse the real
orientation on each fibre, so their signs cancel on
$\gamma^m-\mathbf 1$. Taking the sums and differences defining
$\xi$ therefore gives an orientation-preserving stable real bundle
involution $\widetilde c:\xi\to\xi$ covering $c$. The induced Thom
map $M\widetilde c:M\xi\to M\xi$ preserves the integral Thom class.

The bordism groups of this normal $(n-1)$-type are given by
\[
  G_{k,\xi}
      \cong\pi_k( MO\langle n+1\rangle \wedge M\xi).
\]
The induced involution on twisted bordism is
\[
    C_{\mathrm{bor}}=(\mathrm{id}\wedge M\widetilde c)_*:
       G_{k,\xi}\longrightarrow G_{k,\xi}.
\]
Geometrically, if \([M,s,f]\in G_{2n,\xi}\) is represented by a map
\(f:M\to\CP^\infty\) and a $BO\langle n+1\rangle$-structure \(s\) on
\(\nu_M-f^*\xi\), then
\[
   C_{\mathrm{bor}}[M,s,f]=[M,s,c\circ f],
\]
where we use $\widetilde c$ to identify $f^*\xi$ with $(c\circ f)^*\xi$
in the notation for $s$.

For $n\in\{6,7\}$, we have
$BO\langle n+1\rangle\simeq BO\langle 8\rangle=B\mathrm{String}$.
If $X$ is a smooth complete intersection of complex dimension $n$,
the Lefschetz hyperplane theorem gives
\[
   H^1(X;\Z/2)=0,\qquad H^3(X;\Z)=0.
\]
It follows from the Postnikov tower \cite{BuNa} that a String
structure on an oriented stable bundle over $X$, if it exists,
is unique up to homotopy. In particular, the canonical stable
isomorphism $\nu_X\simeq j^*\xi$ gives the unique String structure
on the oriented difference bundle $\nu_X-j^*\xi$.

\begin{lemma}\label{lem:conj-smoothing}
Let $X$ be a smooth complete intersection of complex dimension
$n\in\{6,7\}$, with canonical normal $(n-1)$-smoothing $(\ast,j)$.
Then
\[
   C_{\mathrm{bor}}[X,\ast,j]=(-1)^n[X,\ast,j].
\]
\end{lemma}

\begin{proof}
Let $k:X\to\overline X$ be the restriction of complex conjugation.
Then $k^*h_{\overline X}=-h_X$, and $k$ has orientation sign
$(-1)^n$. By \cite[proof of Proposition~2.10]{CN}, there is an
orientation-preserving diffeomorphism $t:\overline X\to X$ such
that $i_X\circ t$ is isotopic to $i_{\overline X}$ in the ambient
projective space. Hence $t^*h_X=h_{\overline X}$, and the composite
$\alpha=t\circ k$ satisfies
\[
   \alpha^*h_X=-h_X,\qquad j\circ\alpha\simeq c\circ j.
\]
Uniqueness of the String structure gives
\[
    C_{\mathrm{bor}}[X,\ast,j]=[X,\ast,c\circ j]=[X,\ast,j\circ \alpha]=[X,\ast\circ\alpha ,j\circ \alpha].
\] 
Since $\alpha$ has orientation
sign $(-1)^n$, $[X,\ast\circ\alpha ,j\circ \alpha]=(-1)^n[X,\ast ,j]$.
 This finishes the proof.
\end{proof}

\begin{remark}\label{another_smoothing}
Let $X$ and $X'$ be smooth complete intersections of complex
dimension $n\in\{6,7\}$ with the same Sullivan data. By
\cite[Section~8]{Kreck}, they have a common normal $(n-1)$-type,
with associated bordism groups $G_{k,\xi}$. Write their normal
$(n-1)$-smoothings in this type as $(\ast,j)$ and
$(\widetilde j',j')$, respectively, where $\widetilde j'$ need
not be null-homotopic.

Applying the construction in Lemma~\ref{lem:conj-smoothing} to
$X'$ gives a diffeomorphism $\alpha':X'\to X'$ of orientation
sign $(-1)^n$ such that $j'\circ\alpha'\simeq c\circ j'$.
Put $D'=\nu_{X'}-(j')^*\xi$. Since $c^*\xi\cong\xi$, we have
stable isomorphisms
\[
   (\alpha')^*D'
   \cong \nu_{X'}-(j'\circ\alpha')^*\xi
   \cong \nu_{X'}-(j')^*c^*\xi
   \cong D'.
\]
 Uniqueness of the String structure then gives
$\widetilde j'\circ\alpha'\simeq\widetilde j'$ as maps to
$BO\langle 8\rangle$. Taking the orientation sign of $\alpha'$
into account as in the lemma, we obtain
\[
   C_{\mathrm{bor}}[X',\widetilde j',j']
   =(-1)^n[X',\widetilde j',j'].
\]
\end{remark}

The Atiyah--Hirzebruch spectral sequence for $G_{*,\xi}$ is
\[
E^2_{p,q}=H_p(M\xi;\pi_q(MO\langle n+1\rangle))\Longrightarrow G_{p+q,\xi},
\]
where $M\xi$ is the Thom spectrum of $\xi$ and
$H_*(M\xi;\Z)\cong H_*(\CP^\infty;\Z)$. The skeletal filtration
in total degree $p+q$ is
\[
G_{p+q,\xi}=F_{p+q,0}\supset F_{p+q-1,1}\supset \cdots \supset F_{0,p+q}
\]
with $F_{p,q}/F_{p-1,q+1}\cong E^\infty_{p,q}$.

\begin{proposition}
\label{prop:conjugation-filtration}
Let $X$ and $X'$ be smooth complete intersections of complex
dimension $6$ with the same Sullivan data. Let $\Delta\in G_{12,\xi}$
be the difference of the bordism classes of their normal
$5$-smoothings, taken in a common normal type. If $\Delta_{[1/2]}\ne0$, then it is detected
by a nonzero class in $E^\infty_{p,12-p}[1/2]$ for some $p$ divisible by $4$.
\end{proposition}

\begin{proof}
Equality of the Sullivan data implies that $\Delta$ is rationally zero.
If $\Delta_{[1/2]}\ne0$, it has finite odd order. Choose the least $p$
such that $\Delta_{[1/2]}\in F_{p,12-p}[1/2]$, and let $\delta_p$
denote its nonzero image in the quotient $E^\infty_{p,12-p}[1/2]$.
Since $H_*(M\xi;\Z)$ is free and concentrated in even degrees, $p$ is even.
Suppose that \(p\equiv2\pmod4\).

Lemma~\ref{lem:conj-smoothing} and Remark~\ref{another_smoothing} give $C_{\mathrm{bor}}\Delta=\Delta$.
Thus $C_{\mathrm{bor}}$ fixes $\Delta_{[1/2]}$ and its image $\delta_p$.

The bundle involution \(\widetilde c\) preserves the Thom class of
\(M\xi\), and complex conjugation sends the hyperplane class of
\(\CP^\infty\) to its negative. By the Thom isomorphism, the induced
map on \(H_p(M\xi;\Z)\) is multiplication by
\((-1)^{p/2}=-1\). By naturality, the induced involution acts by
\(-1\) on \(E^2_{p,12-p}\otimes\Z[1/2]\) and hence on
\(E^\infty_{p,12-p}\otimes\Z[1/2]\). Consequently,
\[
    \delta_p=C_{\mathrm{bor}}\delta_p=-\delta_p.
\]
Since $2$ is invertible, $\delta_p=0$, a contradiction. Therefore $4\mid p$.
\end{proof}

In complex dimension $7$, Lemma~\ref{lem:conj-smoothing} and
Remark~\ref{another_smoothing} give the corresponding statement.

\begin{proposition}
\label{prop:conjugation-filtration_7}
Let $X$ and $X'$ be smooth complete intersections of complex
dimension $7$ with the same Sullivan data. Let $\Delta\in G_{14,\xi}$
be the difference of the bordism classes of their normal
$6$-smoothings, taken in a common normal type. If $\Delta_{[1/2]}\ne0$, then it is detected
by a nonzero class in $E^\infty_{p,14-p}[1/2]$ for some $p\equiv2\pmod4$.
\end{proposition}

\subsection{Complex conjugation on normal invariants}
\label{sec:conj-normal-invariants}

Fix a multidegree $\underline d=(d_1,\ldots,d_r)$, and set
$d=\prod_{s=1}^r d_s$ and $Q_d=(QS^0/SO)_d$. Let $\gamma$ denote
the hyperplane line bundle of Section~\ref{sec:conj-bordism}.
Over $P=\CP^k$ or $\CP^\infty$, the tensor power maps
$t_m:S(\gamma)\to S(\gamma^{\otimes m})$, $v\mapsto v^{\otimes m}$,
have fibrewise join
\begin{equation}\label{eq:odd-join}
   g_{\underline d}=t_{d_1}*\cdots*t_{d_r}:
   S(\gamma^{\oplus r})\longrightarrow
   S\left(\bigoplus_{s=1}^r\gamma^{\otimes d_s}\right).
\end{equation}
Each $t_m$ has degree $m$ on the unit circle fibres, so
$g_{\underline d}$ has fibre degree $d$. Explicitly, on the fibre over
$x\in P$, it sends
\[
   \bigl(\sqrt{\lambda_i}\,v_i\bigr)_{i=1}^r
   \longmapsto
   \bigl(\sqrt{\lambda_i}\,v_i^{\otimes d_i}\bigr)_{i=1}^r,
   \qquad
   v_i\in S(\gamma_x),\quad
   \lambda_i\geq 0,\quad \sum_{i=1}^r\lambda_i=1.
\]
Its class in $\mathcal F_d^+(P)$ corresponds under $\mathrm{Br}$ to
$\eta_k(\underline d)$ or $\eta_\infty(\underline d)$, respectively.
For the inclusion $j_k:\CP^k\hookrightarrow\CP^\infty$ we have
$j_k^*\eta_\infty(\underline d)=\eta_k(\underline d)$.
By \cite[Definitions~5.8 and~5.11, Theorem~5.19]{CN},
$\eta_k(\underline d)$ is the normal invariant of the degree-$d$
normal map of $X_k(\underline d)$.

\begin{lemma}\label{lem:odd-conjugation}
For every $k\ge1$, complex conjugation $c:\CP^k\to\CP^k$ satisfies
\[
   c^*\eta_k(\underline d)=\eta_k(\underline d)
   \quad\text{in }[\CP^k,Q_d].
\]
\end{lemma}
\begin{proof}
Let $E=\gamma^{\oplus r}$ and $F=\bigoplus_s\gamma^{\otimes d_s}$,
the source and target bundles in \eqref{eq:odd-join}.
The fibrewise conjugations of Section~\ref{sec:conj-bordism} give
real bundle isomorphisms $\kappa_E:E\to c^*E$ and
$\kappa_F:F\to c^*F$.

In a fibre coordinate on each complex line summand, conjugation
sends $v+iw$ to $v-iw$ and hence has orientation sign $-1$. Since both $E$ and $F$
are direct sums of $r$ complex lines, $\kappa_E$ and $\kappa_F$
both have orientation sign $(-1)^r$.

Since conjugation also fixes the join coordinates $\lambda_i$, we obtain
\begin{equation}\label{c_gd}
   S(\kappa_F)\circ g_{\underline d}
   =(c^*g_{\underline d})\circ S(\kappa_E).
\end{equation}

If $r$ is odd, add a trivial complex line to both $E$ and $F$ and
stabilize $g_{\underline d}$ by taking its fibrewise join with
$\mathrm{id}_{S^1}$. Extend both $\kappa_E$ and $\kappa_F$ by
complex conjugation on the added line. Equation~\eqref{c_gd} still holds,
and both extended bundle isomorphisms have orientation sign
$(-1)^{r+1}=1$. Thus in either case the equivalence relation
defining $\mathcal F_d^+(P)$ gives
\[
   [c^*g_{\underline d}]=[g_{\underline d}]
   \in \mathcal F_d^+(P).
\]
Applying $\mathrm{Br}$ proves the equality.
\end{proof}

\section{Classification for even total degree}\label{sec:even}

Let $n\in\{5,6,7\}$, let $X=X_n(\underline d)$, and retain the hyperplane
map $j:X\to\CP^\infty$ and the stable normal twist $\xi$ of
Section~\ref{sec:conj-bordism}. In these dimensions
$BO\langle n+1\rangle\simeq BO\langle8\rangle$. If $u_8$ is its
universal stable bundle, the map
\[
    BO\langle8\rangle\times\CP^\infty
       \xrightarrow{\,u_8\oplus\xi\,}BO
\]
represents the normal $(n-1)$-type, and $(\ast,j)$ is a normal
$(n-1)$-smoothing of $X$. We denote the resulting bordism group by
$G_{2n,\xi}$.

Let $\ell$ be the number of even entries in $\underline d=(d_1,\ldots,d_r)$,
and write $\bar h\in H^2(\CP^\infty;\Z/2)$ for the reduction of the hyperplane class.
The formula for $\xi$ gives $w(\xi)=(1+\bar h)^{-(n+1+\ell)}$, so
\[
  w_2(\xi)=(n+1+\ell)\bar h,\qquad
  w_4(\xi)=\binom{n+2+\ell}{2}\bar h^2.
\]

\subsection{Classification for \texorpdfstring{$X_5(\underline d)$}{X5(d)}}
Fang and Wang's calculation for $G_{10,\xi}$ gives the following four
cases \cite{FW}.

\begin{center}
\renewcommand{\arraystretch}{1.17}
\begin{tabular}{@{}ccccc@{}}
\hline
Case & $\ell\bmod4$ & $w_2(\xi)$ & $w_4(\xi)$ & $2$-primary torsion\\
\hline
I   & 2 & $0$ & $0$   & $\Z/2$\\
II  & 1 & $\bar h$ & $0$   & $0$\\
III & 0 & $0$ & $\bar h^2$ & $\Z/2$ or $\Z/4$ modulo the bottom cell\\
IV  & 3 & $\bar h$ & $\bar h^2$ & $\Z/2$\\
\hline
\end{tabular}
\end{center}

Write $M\xi$ for the Thom spectrum of $\xi$, normalized to rank zero,
and $\MO$ for the Thom spectrum of $u_8$. The inclusion of the
bottom cell of $M\xi$ induces the edge homomorphism
\[
  \iota:\pi_{10}(\MO)\cong\Z/6
  \longrightarrow G_{10,\xi}\cong\pi_{10}(M\xi\wedge\MO).
\]
In Case~III the table gives the $2$-primary torsion in
$G_{10,\xi}/\im(\iota)$. In the other three cases it gives the $2$-primary
torsion in $G_{10,\xi}$ itself.

At odd primes, Fang and Wang use the Atiyah--Hirzebruch spectral
sequence
\[
  E^2_{p,q}=H_p(M\xi;\pi_q(\MO))
  \ \Longrightarrow\
  \pi_{p+q}(M\xi\wedge\MO)
  \cong\Omega_{p+q}^{O\langle8\rangle}(\xi).
\]
In total degree $10$, the $3$-primary torsion is the image under
$\iota$ of the order-three subgroup of $\pi_{10}(\MO)$.
There is no torsion at primes $p>3$ \cite[Section~5]{FW}.

\begin{lemma}\quad
\begin{itemize}
  \item In Case~I, the torsion subgroup of $G_{10,\xi}$ is $\im(\iota)$.
  \item In Case~II, it is the image under $\iota$ of the order-$3$ subgroup
of $\pi_{10}(\MO)$.
\item In Case~III, every nonzero torsion class in
$G_{10,\xi}/\im(\iota)$ has Adams filtration at most $3$.
\item In Case~IV, the nonzero $2$-torsion class in $G_{10,\xi}$ has Adams filtration $2$.
\end{itemize}
\end{lemma}

\begin{proof}
The odd-primary assertions follow from the edge homomorphism above.
The $2$-primary assertions follow from Figures~3--6 of \cite{FW}.
\end{proof}

The tangent bundle of a complete intersection $X_5(\underline d)$ satisfies
\[
  w_2(X_5(\underline d))
         =\bigl(6+r-\textstyle\sum_i d_i\bigr)j^*\bar h
         =\ell j^*\bar h.
\]
Thus Cases~I and~III are spin, and Cases~II and~IV are nonspin.

\begin{theorem}\label{thm:even-classification}
Let $X=X_5(\underline d)$ and $X'=X_5(\underline d')$ be smooth
complete intersections with the same even total degree, Pontryagin
classes and Euler characteristic. Then $X\cong_{\Diff}^+X'$.
\end{theorem}

\begin{proof}
Choose the normal $4$-smoothings of $X$ and $X'$ over the common normal
$4$-type. Their rational bordism classes agree, since their
characteristic numbers are determined by the total degree and
Pontryagin classes \cite[Section~8]{Kreck}. Their difference in
$G_{10,\xi}$ is therefore torsion. By Traving's bound
\cite[Proposition~11]{Kreck}, both smoothings have mod-two Adams
filtration at least $\nu_2(d)$. The same lower bound holds for their
difference, and
\[
  \nu_2(d)=\sum_i\nu_2(d_i)\ge\ell.
\]

For the exceptional multidegrees $(2)$ and $(2,2)$, the Sullivan
data already determine the multidegree \cite[Remark~1.10]{CN}.
We therefore assume that the multidegrees are nonexceptional.

Each class in $\pi_{10}(\MO)$ is represented by a homotopy
$10$-sphere \cite[proof of Lemma~4.1]{FW}. If the bordism difference
lies in $\im(\iota)$, we may therefore choose $\Sigma$
so that $X$ and $X'\#\Sigma$ have bordant normal
$4$-smoothings. Their Euler characteristics agree, so \cite[Proposition~1.9]{CN} gives
\[
  X\cong_{\Diff}^+X'\#\Sigma.
\]

\emph{Case I.}
All torsion comes from $\iota$, so $X\cong_{\Diff}^+X'\#\Sigma$
for some $\Sigma$. By Corollary~\ref{cor:theta10} we may keep only
the $2$-primary component of $[\Sigma]$. Both $X$ and $X'$ are spin,
so Lemma~\ref{lem:spin-sphere} shows that this component is zero.

\emph{Case II.}
The bordism difference comes from the order-$3$ subgroup of
$\pi_{10}(\MO)$. We may therefore choose $[\Sigma]$ in the
order-$3$ subgroup of $\Theta_{10}$. Corollary~\ref{cor:theta10}
then gives $X\cong_{\Diff}^+X'$.

\emph{Case III.}
Since $d$ is even and $\ell\equiv0\pmod4$, we have $\ell\ge4$.
The bordism difference has filtration at least $4$, while every
nonzero torsion class in $G_{10,\xi}/\im(\iota)$ has filtration at most
$3$. Hence the difference lies in $\im(\iota)$. Both $X$ and $X'$ are
spin, so the argument in Case~I applies.

\emph{Case IV.}
Here $\ell\equiv3\pmod4$, so $\nu_2(d)\ge3$. The only nonzero
$2$-primary torsion class has filtration two. Hence the difference comes
from the order-$3$ subgroup of $\pi_{10}(\MO)$.
The argument in Case~II gives $X\cong_{\Diff}^+X'$.
\end{proof}

\subsection{Classification for \texorpdfstring{$X_6(\underline d)$}{X6(d)}}
Fang and Wang's calculation for $G_{12,\xi}$ gives the following four
cases \cite{FW}.
\begin{center}
\renewcommand{\arraystretch}{1.17}
\begin{tabular}{@{}ccccc@{}}
\hline
Case & $\ell\bmod4$ & $w_2(\xi)$ & $w_4(\xi)$ & $2$-primary torsion\\
\hline
I   & 1 & $0$ & $0$   & $0$\\
II  & 0 & $\bar h$ & $0$   & $\Z/2$\\
III & 3 & $0$ & $\bar h^2$ & $\Z/2$\\
IV  & 2 & $\bar h$ & $\bar h^2$ & $0$\\
\hline
\end{tabular}
\end{center}
The last column gives the $2$-primary torsion of $G_{12,\xi}$
\cite[Section~3, pp.~727--730]{FW}.

The generators in Cases~II and~III are detected by $c_0e_4$ in
Adams filtration three and by $h_2^2e_6$ in filtration two,
respectively.

\begin{theorem}
\label{thm:sixfold-even-degree}
Let $X=X_6(\underline d)$ and $X'=X_6(\underline d')$ be smooth
complete intersections with the same even total degree, Pontryagin
classes and Euler characteristic. Then $X\cong_{\Diff}^+X'$.
\end{theorem}

\begin{proof}
The two complete intersections have a common normal $5$-type. Let
$\Delta\in G_{12,\xi}$ be the difference of their normal $5$-smoothing
classes. Their Sullivan data agree, so $\Delta$ is torsion. By
\cite[Proposition~10]{Kreck}, it suffices to prove that $\Delta=0$.

\medskip
\noindent\emph{The \(2\)-primary component.} By Traving's estimate,
the mod-$2$ Adams filtration of $\Delta$ is at least $\nu_2(d)$, where
\[
  \nu_2(d)=\sum_i\nu_2(d_i)\ge\ell.
\]

In Cases~I and~IV, \(G_{12,\xi}\) has no \(2\)-primary torsion,
so \(\Delta_{(2)}=0\).

In Case~II, \(\ell\equiv0\pmod4\). Since \(d\) is even, \(\ell>0\),
and hence \(\nu_2(d)\ge\ell\ge4\). This excludes the unique nonzero
\(2\)-torsion element, detected by \(c_0e_4\) in Adams
filtration \(3\).

In Case~III, \(\ell\equiv3\pmod4\), so \(\nu_2(d)\ge\ell\ge3\).
The unique nonzero \(2\)-torsion element is detected by \(h_2^2e_6\)
in Adams filtration \(2\), so this class is also excluded. Thus
\(\Delta_{(2)}=0\) in all four cases.

\medskip
\noindent\emph{The odd-primary components.}
Suppose $\Delta_{[1/2]}\ne0$.
By Proposition~\ref{prop:conjugation-filtration}, $\Delta_{[1/2]}$
is detected by odd torsion in $E^\infty_{p,12-p}[1/2]$ for some $p$ divisible by $4$.

We recall the low-dimensional homotopy groups (Table~\ref{tab:string-bordism}) of
$\MO$ \cite{Giambalvo,HoRa1995}.
\begin{table}[htbp]
\centering
\caption{The low-dimensional coefficient groups $\pi_i(\MO)$.}
\label{tab:string-bordism}
\begin{tabular}{c|cccccccccc}
\hline
$i$
&0&1&2&3&4&5&6&7&8&9\\
\hline
$\pi_i(\MO)$
&$\Z$
&$\Z/2$
&$\Z/2$
&$\Z/24$
&$0$
&$0$
&$\Z/2$
&$0$
&$\Z\oplus\Z/2$
&$(\Z/2)^2$
\\
\hline
\end{tabular}

\medskip

\begin{tabular}{c|ccccc}
\hline
$i$&10&11&12&13&14\\
\hline
$\pi_i(\MO)$
&$\Z/6$
&$0$
&$\Z$
&$\Z/3$
&$\Z/2$
\\
\hline
\end{tabular}
\end{table}
In total degree $12$, the only term on the $E^2$-page with odd
torsion is $E^2_{2,10}[1/2]\cong\Z/3$. All other nonzero terms are
torsion-free and remain so on subsequent pages, since every incoming
differential has rationally trivial source in total degree $13$. Thus only the column
$p=2$ can detect odd torsion on the $E^\infty$-page, contrary to
$4\mid p$. Hence $\Delta_{[1/2]}=0$ and therefore $\Delta=0$.
\end{proof}

\subsection{Classification for \texorpdfstring{$X_7(\underline d)$}{X7(d)}}
Let $\iota:\pi_{14}(\MO)\longrightarrow G_{14,\xi}$
be the homomorphism induced by the inclusion of the bottom cell of
$M\xi$, and put
\[
   \overline G_{14,\xi}=G_{14,\xi}/\operatorname{im}(\iota).
\]
Fang and Wang's calculation for $\overline G_{14,\xi}$ gives the
following four cases \cite[Section~3, pp.~725--730]{FW}.

\begin{center}
\renewcommand{\arraystretch}{1.17}
\begin{tabular}{@{}ccccc@{}}
\hline
Case & $\ell\bmod4$ & $w_2(\xi)$ & $w_4(\xi)$
     & $2$-primary torsion of $\overline G_{14,\xi}$\\
\hline
I   & 0 & $0$    & $0$        & $\Z/2$\\
II  & 3 & $\bar h$ & $0$      & $\Z/2$\\
III & 2 & $0$    & $\bar h^2$ & $0$\\
IV  & 1 & $\bar h$ & $\bar h^2$ & $0$\\
\hline
\end{tabular}
\end{center}

The generators in Cases~I and~II are detected by $c_0e_6$ in
Adams filtration three and by $h_2^2e_8$ in Adams filtration two,
respectively \cite[Section~3, pp.~726--728]{FW}.

\begin{theorem}\label{thm:sevenfold-even-degree}
Let $X=X_7(\underline d)$ and $X'=X_7(\underline d')$ be smooth
complete intersections with the same even total degree, Pontryagin
classes and Euler characteristic. Then there is a homotopy
$14$-sphere $\Sigma$ such that $X\cong_{\Diff}^{+} X'\#\Sigma$.
\end{theorem}

\begin{proof}
The two complete intersections have a common normal $6$-type. Let
$\Delta\in G_{14,\xi}$ be the difference of their normal $6$-smoothing
classes. Their Sullivan data agree, so $\Delta$ is torsion. It suffices
to prove that $\Delta\in\im(\iota)$.

\medskip
\noindent\emph{The \(2\)-primary component.} By Traving's estimate,
the mod-$2$ Adams filtration of $\Delta$ is at least $\nu_2(d)$.

In Cases~III and~IV, \(\overline G_{14,\xi}\) has no \(2\)-primary torsion,
so \(\Delta_{(2)}\in\im(\iota_{(2)})\).

In Case~I, \(\ell\equiv0\pmod4\). Since \(d\) is even, \(\ell>0\),
and hence \(\nu_2(d)\ge\ell\ge4\). This excludes the nonzero
\(2\)-torsion element of the quotient, detected by \(c_0e_6\) in Adams
filtration \(3\).

In Case~II, \(\ell\equiv3\pmod4\), so \(\nu_2(d)\ge\ell\ge3\).
The nonzero \(2\)-torsion element of the quotient is detected by
\(h_2^2e_8\) in Adams filtration \(2\), so it is also excluded.
Thus \(\Delta_{(2)}\in\im(\iota_{(2)})\) in all four cases.

\medskip
\noindent\emph{The odd-primary components.}
Suppose $\Delta_{[1/2]}\ne0$.
By Proposition~\ref{prop:conjugation-filtration_7}, $\Delta_{[1/2]}$
is detected by odd torsion in $E^\infty_{p,14-p}[1/2]$ for some $p\equiv 2\pmod 4$.

In total degree $14$, the only term on the $E^2$-page with odd
torsion is $E^2_{4,10}[1/2]\cong\Z/3$. All other nonzero terms are
torsion-free and remain so on subsequent pages, since every incoming
differential has rationally trivial source in total degree $15$
(Table~\ref{tab:string-bordism}). Thus only the column
$p=4$ can detect odd torsion on the $E^\infty$-page, contrary to
$p\equiv 2\pmod 4$. Hence $\Delta_{[1/2]}=0$ and therefore $\Delta\in \im(\iota)$.

Finally, $\pi_{14}(\MO)\cong\Z/2$, and its nonzero
element is represented by a homotopy $14$-sphere
\cite[proof of Lemma~4.1]{FW}. We may therefore choose $\Sigma$
so that $X$ and $X'\#\Sigma$ admit bordant normal $6$-smoothings.
Their Euler characteristics agree, so Kreck's cancellation theorem
\cite[Corollary~4]{Kreck} gives $X\cong_{\Diff}^{+}X'\#\Sigma$.
\end{proof}

\begin{corollary}\label{cor:spin-sevenfold-even-degree}
Let $X=X_7(\underline d)$ and $X'=X_7(\underline d')$ be smooth
spin complete intersections with the same Sullivan data and even
total degree $d$. Then $X\cong_{\Diff}^+ X'$.
\end{corollary}

\begin{proof}
By Theorem~\ref{thm:sevenfold-even-degree}, there is an
orientation-preserving diffeomorphism
\[
   f:X'\#\Sigma\longrightarrow X
\]
for some homotopy $14$-sphere $\Sigma$. Let $h$ and $h'$ be the
hyperplane classes of $X$ and $X'$, respectively. We also write
$h'$ for the corresponding class on $X'\#\Sigma$. Since
$f^*h=\pm h'$ and
\[
   \langle h^7,[X]\rangle
   =\langle (h')^7,[X'\#\Sigma]\rangle=d>0,
\]
we have $f^*h=h'$.

Write $S(Z,x)$ for the principal circle bundle over $Z$ with
first Chern class $x$, and put
\[
   Y=S(X,h),\qquad Y'=S(X',h'),\qquad
   Y_\Sigma=S(X'\#\Sigma,h').
\]
The diffeomorphism $f$ lifts to an orientation-preserving
diffeomorphism $Y_\Sigma\to Y$. By \cite[Theorem~3.4]{CN},
both $Y$ and $Y'$ admit null-bordant framings. In
particular, $Y_\Sigma$ admits such a framing by pullback from $Y$.

Suppose that $\Sigma$ represents the nonzero element of
$\Theta_{14}\cong\mathbb Z/2$. Its stable framing represents
the class $\kappa\in\pi_{14}^S$ detected by $d_0$
\cite{KM,Ravenel}. Choose a null-bordant stable framing $F'$ of
$Y'$. Since $X'$ is spin and $h'$ evaluates to $1$ on a generator
of $\pi_2(X')$, the framed circle in \cite[Lemma~3.6]{CN}
represents $\eta\in\pi_1^S$. Thus \cite[Lemma~3.5]{CN} gives
a stable framing $F_\Sigma$ of $Y_\Sigma$ for which
\[
   [Y_\Sigma,F_\Sigma]
   =[Y',F']+\eta\kappa
   =\eta\kappa
   \qquad\text{in }\Omega_{15}^{\mathrm{fr}}\cong\pi_{15}^S.
\]

It remains to compare $F_\Sigma$ with the null-bordant framing
pulled back from $Y$. By the Lefschetz hyperplane theorem, the
classifying map $X\to\mathbb{CP}^{\infty}$ of $h$ is
$7$-connected. Its homotopy fibre $Y$ is therefore $6$-connected,
and so is $Y_\Sigma$. In particular,
\[
   H^1(Y_\Sigma;\mathbb Z/2)=0,
   \qquad H^3(Y_\Sigma;\mathbb Z)=0.
\]
 Hence the two framings induce the same String structure on
$Y_\Sigma$.

The $\mathrm{tmf}$-Hurewicz homomorphism factors through String
bordism via the String orientation \cite[Section~1.3]{BuNa},
\[
  h_{\mathrm{tmf}}: \pi_{15}^S
   \longrightarrow \Omega_{15}^{\mathrm{String}}
   \longrightarrow \pi_{15}(\mathrm{tmf}_{(2)}).
\]
The two framings must therefore have the same image in
$\pi_{15}(\mathrm{tmf}_{(2)})$. The null-bordant framing has
zero image, whereas $\eta\kappa$ has nonzero image by
\cite[Corollary~7.5]{BMQ}. This contradiction shows that
$[\Sigma]=0$ in $\Theta_{14}$, proving the corollary.
\end{proof}

\begin{remark}\label{rem:tmf-sphere-ambiguity}
More generally, let $X$ be a smooth spin complete intersection of
complex dimension $n\geq 4$, and let $\Sigma$ represent an element
of order two in $\Theta_{2n}$. Choose a stable framing $F$ of
$\Sigma$ and put $\alpha=[\Sigma,F]\in\pi_{2n}^S$. If
\[
   h_{\mathrm{tmf}}(\eta\alpha)\neq 0,
\]
then $X\#\Sigma$ cannot be orientation-preservingly diffeomorphic
to a smooth complete intersection. Indeed, by
\cite[Theorem~3.4 and Lemmas~3.5--3.6]{CN}, the hyperplane circle
bundle of $X\#\Sigma$ has a framing representing $\eta\alpha$.
If $X\#\Sigma$ were diffeomorphic to a complete intersection,
the same bundle would also admit a null-bordant framing, since
changing the sign of the hyperplane class only reverses the circle
orientation. Its total space would be $(n-1)$-connected by the
Lefschetz hyperplane theorem, so the two framings would induce the
same String structure and hence have the same $\mathrm{tmf}$ image.
\end{remark}

\section{Classification for odd total degree}\label{sec:odd}

\begin{theorem}\label{thm:odd-classification}
Let $5\le n\le 9$, and let $X_n(\underline d)$ and $X_n(\underline d')$
be smooth complete intersections with the same Sullivan data and odd
total degree $d$. Then
$
   X_n(\underline d)\cong_{\Diff}^{+}X_n(\underline d').$
\end{theorem}

We use the degree-$d$ normal invariants defined in
Section~\ref{sec:conj-normal-invariants}. The fibre sequence
\begin{equation}\label{eq:odd-fibre}
   (QS^0)_d\xrightarrow{i_d}Q_d\xrightarrow{\delta_d}BSO
\end{equation}
records the difference of the target and source bundles in
\eqref{eq:odd-join}. We write this difference as
\begin{equation}\label{kappa_d}
	   \kappa_{\underline d}
   =\sum_{s=1}^r\bigl([\gamma^{d_s}]_{\mathbb R}
                         -[\gamma]_{\mathbb R}\bigr)
\end{equation}
on each projective space, using the convention
$\gamma^{d_s}=\gamma^{\otimes d_s}$. Thus
$(\delta_d)_*\eta_k(\underline d)=\kappa_{\underline d}$ on $\CP^k$
\cite[Section~5.2 and proof of Lemma~5.32]{CN}.

\subsection{Comparison at the prime \texorpdfstring{$2$}{2}}
\label{sec:odd-at-two}

\begin{proposition}\label{prop:two-local-normal-invariant}
Let $n\ge 5$ and $n\equiv1\pmod4$. Let $X_n(\underline d)$ and
$X_n(\underline d')$ be smooth complete intersections with the same
Sullivan data and odd total degree $d$. Then their degree-$d$ normal
invariants satisfy
$
   \eta_n(\underline d)_{(2)}
   =\eta_n(\underline d')_{(2)}$  in $[\CP^n,(Q_d)_{(2)}].$
\end{proposition}

\begin{proof}
Write $n=2m-1$. Since $n\ge5$ and $n\equiv1\pmod4$, $m$ is odd
and $m\ge3$. Let
$i:\CP^{2m-1}\hookrightarrow\CP^{2m}$ be the inclusion.
Set $b_{\underline d}=j_{2m}^*\eta_\infty(\underline d)$ and
define $b_{\underline d'}$ in the same way. Then
\[
   i^*b_{\underline d}=\eta_n(\underline d)
   \quad\text{and}\quad
   i^*b_{\underline d'}=\eta_n(\underline d').
\]

Since $d$ is odd, the equivalence $\chi_d$ and the Sullivan splitting give
\[
   (Q_d)_{(2)}\xrightarrow[\simeq]{\chi_d}(G/O)_{(2)}
   \xrightarrow[\simeq]{(\mu,\pi)}
      BSO_{(2)}\times(\coker J)_{(2)} .
\]
Let $a,a'\in\widetilde{KO}^0(\CP^{2m})_{(2)}$ be the first
coordinates of $(b_{\underline d})_{(2)}$ and
$(b_{\underline d'})_{(2)}$. Their second coordinates vanish by
\cite[Corollary~5.29]{CN}. It suffices to prove $i^*(a-a')=0$.

The identity for the first coordinate in the proof of
\cite[Theorem~5.18]{MM} gives
\begin{equation}\label{eq:odd-adams}
   (\psi^3-\mathrm{id})(a-a')
   =\kappa_{\underline d}-\kappa_{\underline d'}
   \quad\text{in }\widetilde{KO}^0(\CP^{2m})_{(2)} .
\end{equation}

Let $z$ be a formal variable representing the square of the
hyperplane class. By \cite[Section~2.2, p.~277]{CN}, the total
Pontryagin class of $X_n(\underline d)$ is represented in $\mathbb Z[z]/(z^m)$ by
\[
   P_{\underline d}(z)
   =1+\sum_{j=1}^{m-1}p_j(n,\underline d)\,z^j
   =\frac{(1+z)^{n+r+1}}{\prod_{s=1}^r(1+d_s^2z)}.
\]
Pad the two multidegrees with entries equal to $1$ so that both
have length $r$, and put
\[
   D_{2j}=\sum_{s=1}^r d_s^{2j}-\sum_{s=1}^r(d'_s)^{2j}.
\]
Taking formal logarithms gives
\[
\begin{aligned}
   \log P_{\underline d}(z)-\log P_{\underline d'}(z)
   &=\sum_{s=1}^r
     \bigl(\log(1+(d'_s)^2z)-\log(1+d_s^2z)\bigr)\\
   &=\sum_{j=1}^{m-1}(-1)^j\frac{D_{2j}}{j}\,z^j
     \pmod{z^m}.
\end{aligned}
\]
Since the Sullivan data agree, the two Pontryagin polynomials
are equal. Comparing coefficients gives $D_{2j}=0$ for
$1\le j<m$.

Let $h=c_1(\gamma)$ and $y=[\gamma]_{\mathbb R}-2$. Write
$\operatorname{ch}_{\mathbb C}$ for the Chern character after
complexification. For the line bundle $\gamma^{\otimes t}$,
\cite[Section~4, equation~(4.1)]{Fujii} gives
\[
   \operatorname{ch}_{\mathbb C}([\gamma^t]_{\mathbb R})
   =e^{th}+e^{-th}.
\]
By \eqref{kappa_d},  additivity and the definition of $D_{2j}$, we obtain on $\CP^{2m}$
\[
   \operatorname{ch}_{\mathbb C}
      (\kappa_{\underline d}-\kappa_{\underline d'})
   =\sum_{j=1}^{m}\frac{2D_{2j}}{(2j)!}\,h^{2j}
   =\frac{2D_{2m}}{(2m)!}\,h^{2m} \qquad\text{in } H^*(\CP^{2m};\mathbb Q),
\]
where the last equality uses $D_{2j}=0$ for $1\le j<m$.

Write the Chern character of \(a-a'\) as
\[
   \operatorname{ch}_{\mathbb C}(a-a')
   =\sum_{j=1}^{m} b_j h^{2j}
   \qquad\text{in } H^*(\CP^{2m};\mathbb Q).
\]
Applying \(\operatorname{ch}_{\mathbb C}\) to \eqref{eq:odd-adams}
and using the action of \(\psi^3\) on each component of the Chern
character \cite[Theorem~5.1(iv), (vi)]{Adams1962}, we obtain
\[
   \sum_{j=1}^{m}(3^{2j}-1)b_j h^{2j}
   =\operatorname{ch}_{\mathbb C}
      (\kappa_{\underline d}-\kappa_{\underline d'})
   =\frac{2D_{2m}}{(2m)!}\,h^{2m}.
\]
Comparing coefficients of \(h^{2j}\), we obtain
\[
   b_j=0 \quad (1\leq j<m),
   \qquad
   b_m=\frac{2D_{2m}}{(2m)!\,(3^{2m}-1)}\in \mathbb{Q}.
\]

To recover \(a-a'\) from its Chern character, we write
\[a-a'=\sum_{k=1}^{m}u_k y^k\in \widetilde{KO}^0(\CP^{2m})_{(2)}\] in the basis
\(y,\ldots,y^m\) 
\cite[Theorem~2]{Fujii}. Since
\[
   \operatorname{ch}_{\mathbb C}(y)
   =\operatorname{ch}_{\mathbb C}([\gamma]_{\mathbb{R}})-2
   =e^h+e^{-h}-2
   =h^2+\frac{h^4}{12}+\cdots,
\]
the lowest-degree term of \(\operatorname{ch}_{\mathbb C}(y^k)\)
is \(h^{2k}\), with coefficient \(1\). Comparing the coefficients
of \(h^2,h^4,\ldots,h^{2m-2}\) successively therefore gives
\(u_1=\cdots=u_{m-1}=0\). Finally,
\(\operatorname{ch}_{\mathbb C}(y^m)=h^{2m}\) on \(\CP^{2m}\),
so \(u_m=b_m\). Hence
\begin{equation}\label{eq:odd-top-coefficient}
   a-a'=u_my^m,\qquad
   u_m=\frac{2D_{2m}}{(2m)!\,(3^{2m}-1)}\in \Z_{(2)}.
\end{equation}

It remains to show that \(u_m=2B\) for some \(B\in\mathbb Z_{(2)}\).
Set
\[
   B=\frac{D_{2m}}{(2m)!\,(3^{2m}-1)}.
\]
Since the two multidegrees have the same length and \(D_{2j}=0\)
for \(1\le j<m\), we have
\[
\begin{aligned}
\sum_{s=1}^r\bigl( (d_s^2-1)^m
-\bigl((d'_s)^2-1\bigr)^m\bigr)
&=\sum_{j=1}^{m}(-1)^{m-j}\binom mj D_{2j}\\
&=D_{2m}.
\end{aligned}
\]
Every \(d_s\) and \(d'_s\) is odd, so both \(d_s^2-1\) and
\((d'_s)^2-1\) are divisible by \(8\). Hence \(2^{3m}\mid D_{2m}\).

Since \(m\) is odd, the factorization
\[
   3^{2m}-1=8(1+9+\cdots+9^{m-1})
\]
gives \(v_2(3^{2m}-1)=3\). Moreover,
\[
   v_2((2m)!)
   =\sum_{k\ge1}\left\lfloor\frac{2m}{2^k}\right\rfloor
   \le 2m-1.
\]
Thus, for \(m\ge3\),
\[
   v_2\bigl((2m)!\,(3^{2m}-1)\bigr)
   \le 2m+2 \le 3m.
\]
It follows that \(B\in\mathbb Z_{(2)}\). Since \(i^*(y^m)\) has
order two \cite[Theorem~2]{Fujii}, we conclude that
\[
   i^*(a-a')=2B\,i^*(y^m)=0.
\]
This finishes the proof.
\end{proof}

\begin{corollary}\label{cor:odd-two}
Under the hypotheses of Theorem~\ref{thm:odd-classification},
$
   \eta_n(\underline d)_{(2)}=\eta_n(\underline d')_{(2)}$
   in $[\CP^n,(Q_d)_{(2)}].$
\end{corollary}
\begin{proof}
For $n=5,9$, apply Proposition~\ref{prop:two-local-normal-invariant}.
For $n=6,7,8$, we have $n\not\equiv1\pmod4$, so the equality follows
from \cite[Corollary~5.29 and Lemmas~5.32--5.33]{CN}.
\end{proof}

\subsection{Comparison after inverting \texorpdfstring{$2$}{2}}
\label{sec:odd-away}

\begin{lemma}\label{prop:odd-away}
Under the hypotheses of Theorem~\ref{thm:odd-classification},
$
   \eta_n(\underline d)_{[1/2]}=\eta_n(\underline d')_{[1/2]}$
   in $[\CP^n,Q_d[1/2]].$
\end{lemma}
\begin{proof}
Fix $n$ with $5\le n\le9$, and write $P_k=\CP^k$ for $k\le n$.
Equality of the Sullivan data implies that the underlying stable
bundles $(\delta_d)_*\eta_n(\underline d)$ and
$(\delta_d)_*\eta_n(\underline d')$ on $P_n$ have the same
Pontryagin classes \cite[proof of Lemma~5.32, p.~307]{CN}.
Their classes therefore agree rationally. Since
$\widetilde{KO}^0(P_n)[1/2]$ is torsion-free
\cite[Theorem~2]{Fujii}, they also agree after inverting $2$.
Let
\[
   \theta=\eta_n(\underline d)_{[1/2]}
   \quad\text{and}\quad
   \theta'=\eta_n(\underline d')_{[1/2]}.
\]
After inverting $2$, \eqref{eq:odd-fibre} gives the fibre sequence
\[
   (QS^0)_d[1/2]\xrightarrow{i_d[1/2]}Q_d[1/2]
       \xrightarrow{\delta_d[1/2]}BSO[1/2]
\]
by \cite[Theorem~6.2.6]{MP}. Let $\theta_k$ and $\theta'_k$ be
the restrictions of $\theta$ and $\theta'$ to $P_k$. By naturality,
for every $k\le n$,
\begin{equation}\label{eq:odd-common-bundle}
   (\delta_d[1/2])_*\theta_k=(\delta_d[1/2])_*\theta'_k.
\end{equation}

In positive degrees the fibre $(QS^0)_d[1/2]$ has
homotopy groups $\pi_j^S[1/2]$. By \eqref{eq:odd-common-bundle},
we may view $\theta_4$ and $\theta'_4$ as lifts of a common base map.
The obstructions to a homotopy between these lifts lie in
$\pi_j^S[1/2]$ for $j=2,4,6,8$. All four groups vanish, so
$\theta_4=\theta'_4$. For $5\le k\le n$, let
$q_k:P_k\to P_k/P_{k-1}=S^{2k}$ be the collapse map.
We use the stable stems in \cite[Table~1]{IWX} throughout
the following extensions.

\smallskip
\noindent\emph{The $10$-cell of $P_5$.}
The pinch action \cite[Section~5.2]{CN} gives
$\theta_5=\theta'_5\mathbin{\sharp}u$ for some
$u\in\pi_{10}(Q_d[1/2])$. By Bott periodicity,
$\pi_{10}(BSO[1/2])=\pi_{11}(BSO[1/2])=0$, so
$\pi_{10}(Q_d[1/2])\cong\pi_{10}^S[1/2]\cong\Z/3$.
Choose the pinched disc to be a round ball centred at the origin
of the open cell
$\mathbb C^5$, so conjugation preserves it and has degree $-1$ on
its quotient sphere. Since conjugation fixes both normal invariants
by Lemma~\ref{lem:odd-conjugation}, naturality of the pinch action gives
\[
   \theta'_5\mathbin{\sharp}u
      =\theta'_5\mathbin{\sharp}(-u).
\]
Thus $2u$ fixes $\theta'_5$. Since $3u=0$, we have $u=2(2u)$,
so $u$ also fixes $\theta'_5$. Hence $\theta_5=\theta'_5$.

\smallskip
\noindent\emph{The $12$-cell of $P_6$.}
The pinch action gives
$\theta_6=\theta'_6\mathbin{\sharp}w_6$ for some
$w_6\in\pi_{12}(Q_d[1/2])$. We have the commutative diagram
\[
\begin{tikzcd}[column sep=large, row sep=large]
  \pi_{12}\bigl((QS^0)_d[1/2]\bigr)
    \arrow[r,"{(i_d[1/2])_*}"] \arrow[d,"q_6^*"']
  & \pi_{12}\bigl(Q_d[1/2]\bigr)
    \arrow[r,"{(\delta_d[1/2])_*}"] \arrow[d,"q_6^*"']
  & \pi_{12}\bigl(BSO[1/2]\bigr) \arrow[d,"q_6^*"] \\
  {[P_6,(QS^0)_d[1/2]]} \arrow[r,"{(i_d[1/2])_*}"']
  & {[P_6,Q_d[1/2]]} \arrow[r,"{(\delta_d[1/2])_*}"']
  & {[P_6,BSO[1/2]]}.
\end{tikzcd}
\]
On $BSO[1/2]$ the pinch action adds the pullback along $q_6$.
Thus the diagram and \eqref{eq:odd-common-bundle} give
$q_6^*(\delta_d[1/2])_*w_6=0$. The right vertical map is injective
by the cofibration sequence, since
$\widetilde{KO}^{-1}(P_5)[1/2]=0$ \cite[Theorem~2]{Fujii}.
Hence $w_6$ comes from $\pi_{12}^S[1/2]=0$, and
$\theta_6=\theta'_6$.

\smallskip
\noindent\emph{The $14$-cell of $P_7$.}
By Bott periodicity and the stable $14$-stem calculation,
$\pi_{14}(BSO[1/2])=\pi_{14}^S[1/2]=0$. Exactness gives
$\pi_{14}(Q_d[1/2])=0$, hence $\theta_7=\theta'_7$.

\smallskip
\noindent\emph{The $16$-cell of $P_8$.}
Write $\theta_8=\theta'_8\mathbin{\sharp}w_8$
with $w_8\in\pi_{16}(Q_d[1/2])$. By \eqref{eq:odd-common-bundle},
$q_8^*(\delta_d[1/2])_*w_8=0$. Since
$\widetilde{KO}^{-1}(P_7)[1/2]=0$ \cite[Theorem~2]{Fujii}, the map
\[
   q_8^*:\widetilde{KO}^0(S^{16})[1/2]\longrightarrow
          \widetilde{KO}^0(P_8)[1/2]
\]
is injective. It follows that $w_8$ comes from
$\pi_{16}^S[1/2]=0$. Thus $\theta_8=\theta'_8$.

\smallskip
\noindent\emph{The $18$-cell of $P_9$.}
Both $\pi_{18}^S[1/2]$ and $\pi_{18}(BSO[1/2])$ vanish.
Hence $\pi_{18}(Q_d[1/2])=0$ and $\theta_9=\theta'_9$.
Stopping at $k=n$ gives the required equality in each dimension.
\end{proof}

\begin{proof}[Proof of Theorem~\ref{thm:odd-classification}]
Corollary~\ref{cor:odd-two} and Lemma~\ref{prop:odd-away}
give equality of the two normal invariants at $2$ and after inverting
$2$. They agree integrally by \cite[Lemma~5.26]{CN}. Since the total
degrees and Euler characteristics also agree, \cite[Theorem~5.20]{CN}
gives an orientation-preserving diffeomorphism.
\end{proof}

The first further case requiring a new calculation is the $20$-cell
of $\CP^{10}$. Here $\pi_{20}^S[1/2]\cong\Z/3$
\cite[Table~1]{IWX}, and conjugation has degree $+1$ on
$\CP^{10}/\CP^9=S^{20}$. It remains to determine whether the two
normal invariants differ by a nontrivial pinch action of this
order-three group.

\section*{Declaration on the Use of AI Tools}
The central ideas
of this work were conceived by the authors. In Corollary~\ref{cor:spin-sevenfold-even-degree}, the author
adapted Crowley and Nagy's circle bundle argument to the possible
homotopy $14$-sphere summand and identified $\eta\kappa$ as the
framed bordism class to consider. In discussing the proof,
ChatGPT (OpenAI) suggested using the String orientation and the
$\mathrm{tmf}$-Hurewicz homomorphism to detect this class.
The author also used ChatGPT to help locate references and revise
the English exposition.

\end{document}